\documentclass[11pt,reqno]{amsart}
\usepackage[letterpaper,textwidth=5.85in,textheight=8.65in,centering]{geometry}
\usepackage{amssymb}
\usepackage[hidelinks]{hyperref}
\hypersetup{pdftitle={Local cohomology of edge ideal powers: persistence and sharp thresholds}}
\newtheorem{theorem}{Theorem}[section]
\newtheorem{lemma}[theorem]{Lemma}
\newtheorem{prop}[theorem]{Proposition}
\theoremstyle{remark}
\newtheorem*{remark}{Remark}
\newcommand{\m}{\mathfrak m}
\newcommand{\Z}{\mathbb Z}
\newcommand{\N}{\mathbb N}
\newcommand{\negset}{\operatorname{Neg}}
\newcommand{\supp}{\operatorname{supp}}
\newcommand{\lk}{\operatorname{lk}}
\newcommand{\Ind}{\operatorname{Ind}}
\newcommand{\arx}[1]{\href{https://arxiv.org/abs/#1}{arXiv:#1}}
\title[Local cohomology of edge ideal powers]{Local cohomology of edge ideal powers: persistence and sharp thresholds}

\author{Zheyuan Kong}
\thanks{Zheyuan Kong (corresponding author), Independent Researcher, Shenzhen, China.
\newline ORCID: \href{https://orcid.org/0009-0003-0213-0845}{\mbox{0009-0003-0213-0845}}.}
\date{}
\begin{document}
\begin{abstract}
For the edge ideal of a connected graph, nonvanishing of first
local cohomology of the quotient by an ordinary power persists at
every higher power. This proves a conjecture of Hien, Lam and Trung.
The issue at depth zero is to keep a degree complex disconnected
without assuming that a graph edge joins two of its components.
We choose a witness across several powers and use the Gallai--Edmonds
decomposition to control the effect of duplicating one vertex.
For graphs built from odd cliques with private leaves and a
common neighbor, we determine in every index the powers admitting
nonvanishing in a nonnegative multidegree. For indices below the
minimum number of leaves per clique vertex these thresholds apply
to the whole module, and the restriction on the index is necessary
in general. In this family, at the first power with nonzero first
local cohomology, no graph edge joins distinct components of any
disconnected degree complex in a nonnegative multidegree.
\end{abstract}
\maketitle

\section{The persistence question}

Write $G=(V,E)$ for a finite connected simple graph and $K$ for any field.
Set
\[
 R=K[x_v:v\in V],\qquad I=(x_ix_j:ij\in E),\qquad
 \m=(x_v:v\in V).
\]
All powers below are ordinary unless explicitly indicated. Put
$\negset(b)=\{v:b_v<0\}$ for $b\in\Z^V$ and $\N=\{0,1,\ldots\}$.

\begin{theorem}\label{main}
Let $s\ge1$ be an integer. If $H^1_{\m}(R/I^s)\ne0$, then
$H^1_{\m}(R/I^t)\ne0$ for every integer $t\ge s$. More precisely, for each
$b\in\Z^V$ with $H^1_{\m}(R/I^s)_b\ne0$ and each such $t$, there is a
$c\in\Z^V$ such that
\[
 H^1_{\m}(R/I^t)_c\ne0
 \quad\text{and}\quad \negset(c)=\negset(b).
\]
\end{theorem}

The first assertion at $t=s+1$ is Conjecture~3.6 of Hien, Lam and
Trung \cite{HLT}. The second concerns existence of degrees, not a map on
classes. Neither the positive support nor the degree itself is prescribed.

The distinction between the first and the \emph{first nonzero} local
cohomology module matters here. Wang and Lu \cite[Corollary~4.5]{WL}
prove persistence, including that of negative supports, at the index
$i=\operatorname{depth} R/I^s$. If $H^1_{\m}(R/I^s)\ne0$, this depth is
either one or zero. In the latter case their corollary gives persistence
of $H^0$, not the required assertion about $H^1$. We identify the possible
loss of one index in their argument in Section~\ref{reduction}.

The criterion of Terai and Trung \cite[Proposition~1.6]{TT} separates
a localization at one vertex from disconnectedness in a nonnegative
degree. Hien, Lam and Trung prove persistence in the localization case
and in the presence of an edge of $G$ joining different components of
the degree complex \cite[Propositions 3.1 and 3.2]{HLT}. They also prove
the implication for connected nonbipartite graphs in which every odd cycle
is dominating \cite[Theorem~3.4]{HLT}. Their Theorem~3.5 concerns symbolic
powers.

Our task is to keep a degree complex disconnected when there need not be
such a joining edge. Multiplication by an edge can only remove faces as
we pass to the next power, but it may remove a whole component. Adding a
single variable instead keeps all old faces, but may connect the components.
We use the second operation when all certificates for one component force
the deletion of the same label. Lemma~\ref{copy} then rules out even the
first new edge leaving that component. Otherwise, after an extremal choice
of degree and power, two certificates admit a common edge multiplication.

Section~\ref{example} shows that every edge multiplication can fail
for a fixed witness. A stronger obstruction occurs in the following
family. Take $r\ge2$ disjoint cliques of orders $2m_j+1$, with
$m_j\ge1$. Attach at least $\ell\ge2$ private leaves to each clique
vertex and add one vertex adjacent precisely to all clique vertices.
Put $M=\sum_j m_j$ and $n=2M+r$, the number of clique vertices.

\begin{theorem}\label{higher}
For this family, every $i\ge0$ and every $s\ge1$,
\[
 H^i_{\m}(R/I^s)_a\ne0\text{ for some }a\in\N^V
 \quad\Longleftrightarrow\quad
 i<n\ \text{ and }\ s\ge 1+\max\{M+\lceil i/2\rceil,i\}.
\]
For $i<\ell$ the same criterion holds for the entire module.
At $s=M+2$ the depth is zero, and for every nonnegative degree
with disconnected degree complex, no edge of $G$ joins different
components of that complex.
\end{theorem}

For this family, persistence follows from Morey's leaf formula
\cite[Lemma~2.10]{Morey}. The question is when each index first
appears. For one choice of weights the nonvanishing at the proposed
threshold can be read off from Wang and Lu \cite[Proposition~3.3]{WL}.
The lower bound must rule out \emph{every} earlier choice of weights.
Section~\ref{thresholds} does so and gives an alternative proof of
attainment by explicit cycles. Section~\ref{family} treats the
obstruction for all witnesses.

\section{Degrees and matchings}\label{reduction}

Call $k=s-1$ the budget. For $a\in\N^V$ let
\[
 \Delta(a,k)=\{J\subseteq V:x^a\notin I^{k+1}R_J\},
 \qquad R_J=R[x_j^{-1}:j\in J].
\]
For $b\in\Z^V$ put $a=b^+$ (coordinatewise positive part), $F=\negset(b)$
and $\Delta=\Delta(a,k)$. In particular $a|_F=0$. The degree formula of
Takayama \cite[Lemma~2]{Ta} gives
\begin{equation}\label{cech}
 H^i_{\m}(R/I^{k+1})_b
 \cong \widetilde H^{\,i-|F|-1}(\lk_\Delta F;K).
\end{equation}
Indeed, the summand indexed by $J$ in the \v Cech complex on the variables
has degree-$b$ part spanned by $x^b$ if $F\subseteq J\in\Delta$, and zero
otherwise. In the former case the negative powers are units, and the
restriction maps between surviving lines preserve this basis. Ordering
$F$ first and removing it from each index gives the augmented cochains
on $\{L\subseteq V\setminus F:L\cup F\in\Delta\}$, shifted by $|F|+1$
(up to a common sign in the differential). A nonface has void link,
with all groups zero. The complex $\{\varnothing\}$ instead contributes
$K$ in degree $-1$ only. In degree zero, reduced cohomology measures
functions constant on each component modulo the constant functions.

Thus at $i=1$ there are just two possibilities. For $F=\varnothing$,
the one-skeleton must have at least two nonempty connected components;
we call this \emph{disconnected}. For $F=\{v\}$, the singleton must be
a facet of $\Delta$. In particular $\{\varnothing\}$ at a nonnegative
degree detects $H^0$, not $H^1$. These tests are independent of the
characteristic.

\subsection*{Comparison at depth zero}
In \cite[Lemmas 4.2 and 4.3, (4.4)]{WL}, a nonzero link group in degree
$h=-|F|$ yields, for a suitable admissible set $U$, a nonzero link group
in degree $h-p$ in $\Ind(G-N_G[U])$, the independence complex outside
the closed neighborhood of $U$. Here $p\ge b_U$, the number of bipartite
components of $G[U]$. Reconstruction for the same $F$ adds back $b_U$
to the link degree. We may compare homology and cohomology over $K$.
Since $h-p\ge-1$, a singleton $F$ forces $p=b_U=0$. For empty $F$
the only possible loss is $p=1$, $b_U=0$: the residual independence
complex then consists of the empty face alone. This choice would give
index zero, not one. Minimality of the starting index in their corollary
forces equality $p=b_U$; the calculation does not rule out a different
choice of $U$ when depth is zero. We will work directly with faces.

\subsection*{The cost of a face}
Write $P=G^a$ for the graph with $a_i$ mutually nonadjacent copies of
each label $i$, joining every copy of $i$ to every copy of $j$ for $ij\in E$.
Write $\nu$ for matching number. Let $N_J$ be the set of copies in $P$
whose labels have a neighbor in $J$ in $G$, and abbreviate $N_{\{x\}}$
to $N_x$. A nonindependent $J$ inverts an edge. For independent $J$,
the matching description \cite[(4.1)]{WL} reads
\begin{equation}\label{cost}
 J\in\Delta(a,k)\quad\Longleftrightarrow\quad
 f_a(J):=|N_J|+\nu(P-N_J)\le k .
\end{equation}
In fact, in $R_J$ the neighbors of $J$ give variable generators of $IR_J$.
Edges meeting these neighbors are redundant. The remaining edge generators
use disjoint variables from the linear generators, and the copies of $J$
in $P-N_J$ are isolated. Each occurrence of a variable in a product of
edges uses a different copy; conversely a matching projects to a product
in which edges may repeat. Thus both maxima in \eqref{cost} can be
attained together. This counts factors for an ordinary power.

Let $e_z$ denote a coordinate unit vector. Increasing $a_z$ by one
increases $f_a(J)$ by exactly one if $z$ has a neighbor in $J$; otherwise
the increase is zero or one, since a matching uses the new copy at most
once. In particular
\begin{equation}\label{up}
 \Delta(a,k)\subseteq\Delta(a+e_z,k+1).
\end{equation}
For nonempty negative support there is a direct observation in
\emph{every} index. Choose a neighbor $z$ of a vertex of $F$.
Here $F$ is a face if the piece is nonzero, so $z\notin F$.
Every independent set containing $F$ costs exactly one more after
adding $e_z$. Thus $b+(t-s)e_z$ at power $t\ge s$ has precisely the
original link, even with the same negative exponents. On a one-vertex
graph the quotients are constant. This leaves the following problem.

\begin{prop}\label{step}
If $\Delta(a,k)$ is disconnected for some $a\in\N^V$, then
$\Delta(a',k+1)$ is disconnected for some $a'\in\N^V$.
\end{prop}

\section{Deletion certificates and a single new copy}

For a finite graph $H$ and $T\subseteq V(H)$ set
\[
 q(H)=\sum_{L\text{ component of }H}\left\lfloor |L|/2\right\rfloor,
 \qquad B_H(T)=|T|+q(H-T).
\]
We identify vertex sets with their induced subgraphs when taking orders
or matching numbers. A matching has at most $|T|$ edges meeting $T$,
so $\nu(H)\le B_H(T)$. The Tutte--Berge formula gives equality for some
$T$ \cite[Theorem~1]{GE}.

A \emph{certificate} for a vertex $x$ of $\Delta(a,k)$ is a set $T$ of
copies with $N_x\subseteq T$ and $B_P(T)\le k$. Indeed, writing
$T=N_x\sqcup T'$ gives $B_P(T)=|N_x|+B_{P-N_x}(T')$, so that the minimum
subject to this inclusion is $f_a(\{x\})$. We call $T$ \emph{whole} if
it is a union of complete label classes. A whole certificate deletes a
positive label if it contains every copy, and avoids it otherwise.

\begin{lemma}\label{whole}
Every certificate contains a whole certificate. In particular, if every
whole certificate for $x$ deletes $z$, every certificate for $x$ contains
all copies of $z$.
\end{lemma}
\begin{proof}
If some but not all copies of a label are deleted, restore the deleted
ones. None is forced by $N_x$. All surviving neighbors already belong
to the component of a surviving copy. Thus the restored copies either
remain isolated or enlarge just one component, increasing $q$ by at most
their number. Iteration only shrinks the deletion set. A copy originally
outside it therefore stays outside.
\end{proof}

\begin{lemma}[Single-copy lemma]\label{copy}
Suppose $f_a(\{x\})=k$, $a_z>0$, and every whole certificate for $x$
deletes $z$. Then the faces containing $x$ are exactly the same in
$\Delta(a,k)$ and $\Delta(a+e_z,k+1)$.
\end{lemma}
\begin{proof}
By \eqref{up} we need only exclude new faces. Let $J$ be independent
with $x\in J$. If $z$ has a neighbor in $J$, the exact increase in cost
settles the claim. Otherwise put
\[
 H=P-N_x,\qquad W=N_J\setminus N_x,\qquad m=\nu(H)=k-|N_x|.
\]
Choose a copy $u$ of $z$ in $H$ and adjoin a nonadjacent twin $u'$ with
the same neighbors to form $H^+$. Neither $N_x$ nor $W$ contains any
copy of $z$. Subtracting $|N_x|$ from both costs in \eqref{cost}, we
must prove
\begin{equation}\label{target}
 |W|+\nu(H-W)>m\quad\Longrightarrow\quad
 |W|+\nu(H^+-W)\ge m+2 .
\end{equation}
Every $T$ with $B_H(T)=m$ contains $u$: otherwise $N_x\cup T$ would
be a certificate missing $u$, contrary to Lemma~\ref{whole}.
The only delicate case in \eqref{target} is an old cost of $m+1$:
the extra copy must then supply one more matching edge after deletion.

\smallskip\noindent\emph{The surplus before duplication.}
Use the Gallai--Edmonds decomposition of $H$ \cite[Theorem~2]{GE}.
Let $D$ consist of the vertices missed by at least one maximum matching,
$A$ of their neighbors outside $D$, and $C$ of the remaining vertices.
The odd components $D_i$ of $H-A$ make up $D$ and are factor-critical:
deleting any one vertex leaves a perfect matching. The even components
make up $C$, and with $d_i=(|D_i|-1)/2$ we have
\[
 m=B_H(A)=|A|+\sum_i d_i+|C|/2 .
\]
In particular $u\in A$. Equality requires every maximum matching to
have $|A|$ edges meeting $A$, none internal to $A$, and to attain every
component bound internally. Thus $C$ is perfectly matched internally,
and vertices of $A$ are matched into distinct $D_i$.

For nonempty $S\subseteq A$ let $r(S)$ count the $D_i$ adjacent to $S$.
At least one such component exists. Choose one and take a maximum matching
missing a vertex there, as allowed by the definition of $D$. Its $d_i$
internal edges cover all but the missed vertex, so this matching sends
all of $S$ into other neighboring components. Consequently
$r(S)\ge |S|+1$. We claim the stronger bound
\begin{equation}\label{surplus}
 r(S)\ge |S|+2\qquad (u\in S\subseteq A).
\end{equation}
Indeed, restore $S$ from the deletion set $A$. Only $S$, its $r(S)$
neighboring odd components and the adjacent even components can enter
the changed components. Taking the floor after pooling their orders gives
an upper bound on the new sum of floors. The even orders contribute
exactly their old halves to this bound, so
\[
 B_H(A\setminus S)\le
 m-|S|+\left\lfloor\frac{|S|+r(S)}2\right\rfloor .
\]
If $r(S)=|S|+1$, the right side is $m$. This would be an equality set
omitting $u$, proving \eqref{surplus} by contradiction.

\smallskip\noindent\emph{Matching after duplication and deletion.}
Use the bipartite incidence graph between $A^+=A\cup\{u'\}$ and the old
components $D_i$, not a new canonical decomposition. Every nonempty
left subset has at least one more neighbor than its size. If it contains
both twins, identify them and apply \eqref{surplus}; if it contains only
$u'$, rename it $u$; otherwise use the original surplus.

Put $W_A=W\cap A$, $W_C=W\cap C$, $W_i=W\cap D_i$, and let $h$ count
the nonempty $W_i$. Remove $W_A$ on the left and forbid the $h$ touched
components on the right. A nonempty remaining left subset $S$ still has
at least $|S|+1-h$ neighbors. Adding $\max(0,h-1)$ universal right
vertices therefore gives Hall's condition \cite[Theorem~1.5]{Hall}.
Discarding these auxiliary vertices leaves at most $\max(0,h-1)$
unmatched left vertices.

Realize each assigned incidence by an edge to one vertex of its component.
Factor-criticality leaves $d_i$ internal edges there, and an unused untouched
component also supplies $d_i$. For a touched component,
\[
 |W_i|+\nu(D_i-W_i)\ge d_i+1:
\]
the first deletion costs no matching edge and each further deletion costs
at most one. These matchings are disjoint from one another and from a
maximum matching of $C-W_C$. Adding the deletion costs, including $|W_A|$,
gives
\begin{align*}
 |W|+\nu(H^+-W)
 &\ge |A|+1-\max(0,h-1)+\sum_i d_i+h\\
 &\qquad{}+|W_C|+\nu(C-W_C).
\end{align*}
If $h\ge1$, the last line contributes at least $|C|/2$ by the perfect
matching of $C$. The bound is then $m+1+h-(h-1)=m+2$.

If $h=0$, we need an upper bound on the old cost. Retain the actual
contribution from $C$ rather than replacing it by $|C|/2$. Set
\[
 L=|A|+\sum_i d_i+|W_C|+\nu(C-W_C).
\]
The new lower bound is $L+1$. In $H-W$ at most $|A|-|W_A|$ matching
edges meet the remaining part of $A$, and there are no edges from $D$
to $C$. Thus $|W|+\nu(H-W)\le L$. The premise of \eqref{target} forces
$L\ge m+1$, as required.
\end{proof}

\begin{remark}
Membership in $A$ alone would not suffice. In $K_{2,3}$ duplicate a
vertex on the side of size two and delete one on the other side.
Then $m=2$ and both costs in \eqref{target} equal three; the
empty deletion set was optimal. Nor do we need strict increase for all
$W$: in $K_{2,4}$ the same duplication with two opposite vertices
deleted gives both costs equal to four.
\end{remark}

\section{Choosing the witness}\label{extremal}

\begin{proof}[Proof of Proposition~\ref{step}]
Suppose some budget $k_0$ admits a disconnected complex but $k_0+1$
admits none in nonnegative degrees. Among all pairs $(a,k)$ with
$0\le k\le k_0$ and $\Delta(a,k)$ disconnected, minimize lexicographically
\[
 \bigl(|\supp a|,-k\bigr),\qquad \supp a=\{i:a_i>0\}.
\]
The objective takes only finitely many values. Write $\Delta=\Delta(a,k)$
and $P=G^a$. A disconnected complex at $k+1$ with no larger support size
is impossible: it contradicts the choice if $k<k_0$, and the supposition
if $k=k_0$. A smaller support at \emph{any} allowed budget is likewise
impossible. We will use the latter observation even when the budget drops
by several units.

\smallskip\noindent\emph{Edges and tight vertices.}
For $ij\in E$, multiplication by $x_ix_j$ preserves each localized
membership when passing from $I^{k+1}$ to $I^{k+2}$. Thus
\begin{equation}\label{edge}
 \Delta(a+e_i+e_j,k+1)\subseteq\Delta.
\end{equation}
It therefore suffices to retain one vertex from
each of two different components. If $i,j$ themselves lie in different
components, both survive: at $i$ the new copy of $j$ is counted in $N_i$
and the new copy of $i$ is isolated outside $N_i$, and conversely at $j$.
As in \cite[Proposition~3.2]{HLT}, we can repeat the same operation,
since the endpoints stay separated. This reaches $k_0+1$ even if the
support initially grows. Thus no such edge exists.

If $|P|\le k$, every independent set has cost at most $k$, so any two
vertices of different components are adjacent in $G$, a contradiction.
Also $P$ has no isolated copy. Indeed, its label $i$ would have
$N_i=\varnothing$ and $f_a(\{i\})=\nu(P)\le k$ since the empty face is
present. Every other vertex $j$ of $\Delta$ nonadjacent to $i$ in $G$
would satisfy $f_a(\{i,j\})=f_a(\{j\})$, again forcing an edge of $G$
across components.

Given a whole certificate $T$ for a vertex $x$, there are two ways for
an edge on positive labels to retain $x$:
\begin{itemize}
\item If both labels survive in $P-T$, their new copies enlarge just
one component by two vertices. The same deletion set works, since $q$
increases by one.
\item If one survives as an isolated copy in $P-T$ and the other is
deleted, delete also the new copy of the latter. The other new copy
is isolated, so only the deletion cost rises by one.
\end{itemize}
In both cases all required neighbor copies of $x$ are still deleted,
since surviving labels are not neighbors of $x$. There is always such
an edge: $|T|\le k<|P|$, and a remaining copy has a neighbor in $P$.
If a vertex in another component had cost less than $k$, it too would
survive this operation, since adding two copies raises cost by at most
two. Choosing $x$ outside the component of any proposed slack vertex
therefore proves
\begin{equation}\label{tight}
 f_a(\{x\})=k\qquad\text{for every vertex }x\text{ of }\Delta.
\end{equation}

\smallskip\noindent\emph{Which labels can a component delete?}
A certificate for a component means a certificate for some vertex in it.
No two whole certificates for different components can both delete
\emph{all} copies of the same positive label $z$. Otherwise put $d=a_z$.
We have $1\le d\le k$. Pass to $(a-de_z,k-d)$, removing those $d$
copies from each certificate. The respective remaining graphs are
unchanged. Each deletion set still contains the required neighborhood
in the smaller graph and its cost drops by $d$, so both vertices survive.
Moreover
\[
 \Delta(a-de_z,k-d)\subseteq\Delta(a,k),
\]
since restoring $d$ copies increases any independent set's cost by at
most $d$. The vertices are still separated. This contradicts support
minimality, not a persistence assertion at a lower power. This is why
support size was minimized before the budget was maximized.

On the other hand, for each component $X$ and each positive label $z$
there exists a whole certificate for $X$ avoiding $z$. If not, every
whole certificate for every vertex in $X$ deletes $z$. By \eqref{tight}
and Lemma~\ref{copy}, adding $e_z$ and raising the budget by one changes
no face containing any vertex of $X$. All old faces survive by \eqref{up}.
Even a path through new vertices would need a first new edge leaving
$X$. Thus we still have disconnectedness with unchanged support, which
is impossible.

\smallskip\noindent\emph{A common edge.}
Fix distinct components $X,Y$. If every whole certificate for $X$ is
empty, take an edge on positive labels retaining a vertex of $Y$ as
above. It is internal to the remaining graph for the empty certificate
as well. Otherwise choose a label $z$ deleted by some whole certificate
for $X$. Every whole certificate for $Y$ now avoids $z$. Choose a
possibly different whole certificate $T$ for $X$ avoiding $z$.

If a copy of $z$ has a neighbor of label $w$ in $P-T$, choose a whole
certificate for $Y$ avoiding $w$. It already avoids $z$, so $zw$ is
internal to both remaining graphs. If instead the copy is isolated
in $P-T$, take any neighbor in $P$, of label $w$. Then $T$ deletes $w$,
so every whole certificate for $Y$ avoids both $w$ and $z$. The edge
$zw$ works by the isolated-copy rule for $X$ and the internal-edge rule
for $Y$. In all cases \eqref{edge} yields a disconnected complex at
$k+1$ without enlarging the support. This final contradiction proves
the proposition.
\end{proof}

\begin{proof}[Proof of Theorem~\ref{main}]
Starting with $b$, iterate Proposition~\ref{step} if $\negset(b)$ is
empty, and the link observation following \eqref{up} if it is a
singleton, with the one-vertex exception handled there. Formula
\eqref{cech} excludes every other negative support and gives nonvanishing
at each step. A nonzero multigraded module has a nonzero graded piece,
so the ungraded assertion follows.
\end{proof}

\begin{remark}
The proof of Proposition~\ref{step} does not use connectedness of $G$.
Together with localization, this also describes the case
$|F|=i-1$ in any index $i$. Indeed, let $F$ be independent,
$B=G-N_G[F]$ and $w=\sum_{v\in N_G(F)}a_v$, where $N_G(F)$ is the
open neighborhood. By \eqref{cost} the link at $F$ is void for $w>k$
and otherwise is the degree complex of $B$ at $(a|_B,k-w)$:
the neighbors of $F$ have already been charged and removed.
For $|F|=i-1$ one needs this complex to be disconnected.
Consequently such a negative support occurs at power $s$ exactly
when $B$ admits a disconnected nonnegative degree complex at power
$s$. In one direction apply Proposition~\ref{step} $w$ times;
in the other, extend by zeros and put $-1$ on $F$.
\end{remark}

\section{What can fail for a fixed witness}\label{example}

Let $A=\{0,\ldots,5\}$ and $B=\{6,\ldots,11\}$. On each side put two
disjoint triangles on consecutive triples, and join the sides completely.
Add $X=\{12,13\}$ and $Y=\{14,15\}$, with each vertex of $X$ adjacent
precisely to $A$ and each vertex of $Y$ precisely to $B$. Let $a$ be
one on $A\cup B$ and zero elsewhere.

At $s=9$ the components of $\Delta(a,8)$ are $X$ and $Y$. Indeed,
a vertex of $X$ or $Y$ costs $6+2=8$, as does its pair with its twin;
a mixed pair costs $12$. An inner vertex costs $6+2+1=9$, counting
the opposite side, its two triangle neighbors and one edge of the
other triangle on its side. The quotient has depth zero: add one to
each of the first five coordinates of $a$. The resulting total is $17$,
so nine edges cannot divide the monomial. Yet every vertex costs at
least nine. Inner costs cannot decrease, $X$ sees eleven copies, and
after deleting $B$ the two triangles on $A$ give at least three matching
edges. Hence only the empty face remains, giving $H^0$ by \eqref{cech}.

At $s=10$ multiplication of this original $x^a$ by \emph{any} edge
fails to give disconnectedness. By \eqref{edge} only $X$ and $Y$ can
survive. Within each pair the two singleton costs and the pair cost
coincide because the neighborhoods agree. Up to interchanging the sides,
the new costs for their vertices are
\[
\begin{array}{c|ccc}
 \text{edge type}& A\text{--}B & \text{within }A & A\text{--}X\\ \hline
 X&7+3&8+2&7+2\\
 Y&7+3&6+3&6+4
\end{array}
\]
For the residual matchings, a triangle with one vertex doubled or two
distinct vertices doubled has matching number two. In the last column
the extra $X$ copy is isolated after deleting $A$; after deleting $B$
it can match into the unaltered triangle of $A$, leaving an edge there
and two in the enlarged triangle. Thus at the new budget of nine the
36 edges between $A$ and $B$ leave only the empty face, and the other
36 edges leave just one pair.

This failure concerns only the choice of starting witness. Even $a$
itself still works at $s=10$: the components are $A\cup Y$ and $B\cup X$.
Each inner vertex forms a face with either twin on its opposite side
at unchanged cost nine, and no edge of the complex crosses this partition.
More generally, the edge $\{0,6\}$ dominates the graph. For every $s\ge2$ take
$(s-1)(e_0+e_6)$. Vertices adjacent to both endpoints cost $2(s-1)$;
those adjacent to just one cost $s-1$. The latter split according to
which endpoint they see, with $0$ and $6$ in different parts and no
face meeting both. Thus on this very graph the crossing-edge construction
of \cite[Proposition~3.2]{HLT} works indefinitely from another witness.

\section{Higher indices on cliques with leaves}\label{thresholds}

Call the original clique vertices \emph{centers}, the cliques
$C_1,\ldots,C_r$, and the extra vertex $h$. A block consists of
$C_j$ and its leaves. We first reduce the number of vertices of
the complex, without changing its reduced cohomology.

\begin{lemma}\label{reduce}
For any nonnegative degree $a$, the complex $\Delta(a,k)$ retracts
by successive vertex deletions preserving homotopy type onto its
restriction to one chosen leaf per center. If any center has weight
zero, all reduced cohomology vanishes. Moreover no nonempty negative
support of size less than $\ell$ contributes in any index.
\end{lemma}
\begin{proof}
Whenever every face containing $v$ can be enlarged by $u\ne v$
(possibly already in the face), send $v$ to $u$ and fix all other
vertices. This is a retraction onto the deletion of $v$; the straight
line homotopy to the identity stays within the enlarged faces.
We skip absent vertices. For a center $v$ use the chosen leaf of
another center in its clique: its parent is already forbidden and
its copies are already charged in \eqref{cost}. For $h$ use any chosen
leaf. Finally send each remaining unchosen leaf to its chosen twin.
If a center has weight zero, its chosen leaf can be added to any
face of the restriction at no cost. The result is void or a cone.

For a nonempty independent $F$ with $|F|<\ell$, some center outside
$F$ neighbors $F$: use a parent, a clique neighbor, or a neighbor
of $h$. At least one of its leaves lies outside $F$ and is isolated
in $G-N_G[F]$. The link description above gives a void complex or
a cone on that leaf.
\end{proof}

Identify each chosen leaf with its parent when indexing subsets $S$
of the restriction. Write $S_j=S\cap C_j$ and
\[
 \rho(S)=\sum_j\left\lceil |S_j|/2\right\rceil .
\]
If all centers have positive weight, the cost of the leaves indexed
by $S$ is at least
\begin{equation}\label{rho}
 \sum_j\left(|S_j|+\left\lfloor
 \frac{2m_j+1-|S_j|}{2}\right\rfloor\right)=M+\rho(S).
\end{equation}
Indeed we can charge one copy of each parent in $S$ and match the
remaining centers within cliques using one copy apiece. Equality
holds for unit center weights and zero elsewhere. Since
$|S|\le2\rho(S)$ and the cost is at least $|S|$, a face with
$i$ vertices requires
\[
 k\ge k_i:=\max\{M+\lceil i/2\rceil,i\}.
\]
Such a face is necessary for nonzero reduced cohomology in degree
$i-1$. Moreover a complex on $n$ vertices has no reduced cohomology
in degrees at least $n-1$: it either lacks the full face or is a
simplex. This proves necessity in Theorem~\ref{higher}; for $i<\ell$
use also Lemma~\ref{reduce} and $|F|\le i$ in \eqref{cech}.

At $k=M$ unit center weights and zero elsewhere leave only the
empty face, so $H^0\ne0$. This depth-zero conclusion also follows
from \cite[Theorem~4.4]{LT}: the centers dominate and their induced
graph has odd-ear invariant $M$, using a spanning odd cycle in
each clique.
At $k=M+1$ the unit weights give precisely the disjoint union
of the complete graphs on the $C_j$ in the restriction, with no
higher faces. In particular both indices one and two occur.

\subsection*{Passing to larger budgets}
If $u$ is a leaf with parent $v$, then
$(I^{s+1}:x_u x_v)=I^s$ by \cite[Lemma~2.10]{Morey}.
Indeed, in a product of $s+1$ edges dividing $x_u x_v$ times a
monomial, discard a leaf edge if present; otherwise discard an
edge using the extra parent variable, or any edge if none does.
The remaining product divides the monomial itself. Localizing
the equality gives
\[
 \Delta(a+e_u+e_v,k+1)=\Delta(a,k).
\]
Thus it suffices to construct cycles at $k_i$ with unit center
weights and zero elsewhere. This argument applies to any graph
with a leaf and does not determine the starting budget.

\subsection*{The unit weights and the secant complex}
Let $Q$ be the disjoint union of the cliques, without the leaves or $h$.
At budget $M+q$, with unit center weights and zero elsewhere,
\eqref{rho} identifies the restriction with the secant complex
$\Sigma_q(Q)$ of Wang and Lu: $\rho(S)=|S|-\nu(Q[S])$, where
$\nu$ is the matching number. In their notation $\mu(Q)=M$, since
in a clique an even set $T$ has minimum $T$-join size $|T|/2$.
By \cite[(2.7), Lemma~3.1 and Proposition~3.3]{WL}, reduced homology
in degree $i-1$ is nonzero exactly when
\[
 i=2q-j,\qquad 0\le j\le r-1,\qquad 0\le q-j\le M
\]
for some integer $j$. Here the Betti numbers are those of the
complementary edge \emph{ideal} power, not its quotient.
At $q=k_i-M$ take $j$ to be the parity of $i$ for $i\le 2M$,
and $j=i-2M$ for $2M<i<n$. This gives attainment over any field
by duality. We give a direct chain proof below.

\subsection*{Cycles at the lower bound}
Use augmented chains over $K$ with vertices ordered by blocks.
Write $\partial T$ for the oriented boundary of the simplex on
a nonempty set $T$. Joins of these boundaries are cycles: deletions
in each factor cancel in pairs. For $|T|=1$ the boundary is the
empty face, the identity for joins. Denote the restricted complex
at budget $k_i$ by $L$. For $i\le2M$ it consists exactly of
the sets with $\rho(S)\le\lceil i/2\rceil$ by \eqref{rho}.

\smallskip\noindent\emph{Even indices $i=2d$, $1\le d\le M$.}
Choose integers $0\le q_j\le m_j$ summing to $d$ and sets
$T_j\subseteq C_j$ of size $2q_j+1$.
The join of the $\partial T_j$ is a nonzero cycle whose terms have
$2q_j$ vertices per block. Thus $\rho=d$ and all terms lie in $L$.
No face of $L$ has more than $2d$ vertices, so the cycle cannot bound.
At $d=M$ this is the join of all $\partial C_j$.

\smallskip\noindent\emph{Indices $2M<i<n$.}
Now $k_i=i$. Partition the $r$ cliques into $n-i$ nonempty groups.
For each group take the boundary of the simplex on its union of
centers, and join these boundaries. A term omits just one center per
group, hence at most one per clique. No edge remains among the omitted
centers, so the cost is exactly the number $i$ of selected centers.
Again no larger face is possible.

\smallskip\noindent\emph{Odd indices $i=2d-1$, $1\le d\le M$.}
Take $0\le q_j\le m_j$ summing to $d-1$ and choose $T_j\subseteq C_j$
of size $2q_j+1$. Join $\partial(T_1\cup T_2)$ with all
$\partial T_j$ for $j\ge3$.
Each term has $2d-1$ vertices: one of the first two blocks has
$2q_j+1$ vertices and all others have $2q_j$. Thus $\rho=d$
and the cycle lies in $L$.

Here faces of size $2d$ could fill the cycle. To rule this out,
fix $E_j\subset T_j$ of size $2q_j$ for every $j$.
On the full simplex of block 1 let $\eta$ be the indicator cochain
of $E_1$ in the chosen orientation, allowing augmented degree $-1$.
Define a cochain on the $(2d-2)$-faces $S$ of $L$ by
\[
 \varphi(S)=
 \begin{cases}
  (\delta\eta)(S_1),& S_j=E_j\text{ for all }j\ge2,\\
  0,&\text{otherwise}.
 \end{cases}
\]
Every face of size $2d$ has even size in each block by
the bound $\rho\le d$. Thus a deletion contributing to $\delta\varphi$
must be in block 1, the only odd block of a contributing subface.
If the other blocks agree with the $E_j$, the sum is
$\delta^2\eta=0$; otherwise every term vanishes.
On our cycle just one term contributes,
namely $T_1\cup E_2\cup\cdots\cup E_r$, with value up to sign
$(\delta\eta)(T_1)=\pm1$. This proves nonvanishing over every field,
including for $d=1$ in reduced degree zero.

Over a field the corresponding reduced cohomology groups are
therefore nonzero. Formula \eqref{cech} and the leaf formula give
the asserted thresholds, including depth zero at $s=M+2$.

\begin{remark}[The cutoff for negative supports]
Take two triangles with exactly four leaves per center. At $i=4$
the nonnegative threshold is $s=5$, but $H^4_{\m}(R/I^4)\ne0$.
Indeed let $F$ consist of the four leaves of one center, put $-1$
on $F$ and zero on their parent. Outside $N_G[F]$ put weight one
on $h$ and all five remaining centers, double one center of the
intact triangle, and put zero elsewhere. The link uses budget three.
The seven copies form a factor-critical graph: deleting $h$ leaves
an edge and a triangle with one vertex doubled, both perfectly
matchable. Deleting an endpoint of the edge instead allows $h$ to
match its partner. After any deletion from the doubled triangle,
match one remaining edge there and send the last copy to $h$,
keeping the other block's edge.
Thus the empty face costs three. Every singleton in the residual
graph charges at least one copy; deleting the first such copy leaves
three matching edges and each further deletion loses at most one.
Hence all singletons cost at least four. The link is
$\{\varnothing\}$, giving the claim by \eqref{cech}.
\end{remark}

\section{Obstructions for all witnesses}\label{family}

\begin{proof}[Completion of the proof of Theorem~\ref{higher}]
Fix $k=M+1$ and \emph{any} nonnegative degree giving a disconnected
complex. All centers have positive weight by Lemma~\ref{reduce}.
Call a vertex present if it belongs to the complex. The vertex $h$
is absent since it costs at least $2M+r$. A center in $C_j$ costs
at least $2m_j+(M-m_j)$, counting its clique neighbors and matching
in the other cliques. Hence only triangles can have present centers.
Two present centers in a triangle connect through a leaf of the third.

It remains to connect a present center $x$ to any present leaf $L$
of its own. Let $y,z$ be the other triangle vertices. Equality in the
center bound forces $a_y=a_z=1$ and zero weight on $h$ and all leaves
of $x$. Equality in \eqref{rho} for $L$ forces $a_x=1$ and matching
number one in this block after deleting $x$: the zero weight of $h$
separates the blocks, and each other block must attain its lower
bound $m_j$. If both $y$ and $z$ had positive-weight leaves we could
match two private edges. Say $z$ has none. For a leaf $L'$ of $y$,
charging $x,y$ leaves no edge in this block. Thus $\{L,L'\}$ costs
$2+(M-1)$ and $\{L',x\}$ is a face as well. This exhausts the edges
of $G$ whose endpoints are present.
\end{proof}

At every power a singleton negative support is excluded by
Lemma~\ref{reduce}. Equivalently, deleting any closed vertex
neighborhood leaves an isolated variable, regular modulo every
power of the residual edge ideal; see \cite[Lemma~1.7]{HLT}.
Thus at $s=M+2$ neither hypothesis of \cite[Propositions 3.1
and 3.2]{HLT} can be obtained by changing the witness.
Nevertheless every leaf edge preserves the complex, as just seen.
We make no assertion about crossing edges at later powers.

There is a separate obstruction to \cite[Lemma~4.3, (4.4)]{WL}.
It applies in every positive index with empty negative support,
even if the cliques are replaced by arbitrary connected nonbipartite
graphs. Keep the leaves and $h$ as before.

\begin{prop}
For any $U$ inducing a graph without isolated vertices, including
$U=\varnothing$, put $B=G-N_G[U]$ and let $b_U$ count the bipartite
components of $G[U]$. Then
\[
 \widetilde H_{i-1-b_U}(\Ind(B);K)=0\qquad(i\ge1).
\]
\end{prop}
\begin{proof}
If a center is missing from $U$, its leaves cannot be in $U$ and
survive in $B$. If any such center neighbors $U$, its leaves are
isolated in $B$, giving a cone. Otherwise all missing centers survive
and form entire blocks together with their leaves, since no edge joins
a missing center to a chosen one. These blocks, possibly with $h$,
constitute $B$. In the independence complex each center can be sent
to a leaf of a neighboring center as in Lemma~\ref{reduce}, and $h$,
if present, to any leaf. What remains is a nonempty simplex.
Finally, if all centers belong to $U$, then $B$ is empty and every
component of $G[U]$ contains a nonbipartite block of centers.
Thus $b_U=0$ and the only nonzero reduced group is in degree $-1$.
\end{proof}

The proposition concerns the specific shift by $b_U$ with the
negative support fixed. It does not rule out reconstructions with
a different shift or methods using other complexes.

\section*{Declaration of generative AI and AI-assisted technologies\texorpdfstring{\\}{ }in the manuscript preparation process.}
\noindent
AI tools were used only for translation, language editing, and assistance with formal verification in Lean.

\par\nobreak\vspace{0.3\baselineskip}
\end{document}